\documentclass[12pt,a4paper]{amsart}
\usepackage{amsmath,amssymb,amsthm}
\usepackage{csquotes}
\usepackage[a4paper]{geometry}
\usepackage{hyperref}

\newtheorem{theorem}{Theorem}
\newtheorem{proposition}[theorem]{Proposition}
\newtheorem{lemma}[theorem]{Lemma}
\newtheorem{corollary}[theorem]{Corollary}
\theoremstyle{definition}
\newtheorem*{definition}{Definition}

\theoremstyle{remark}

\newcommand{\row}[2]{#1_1,\dots,#1_{#2}}
\newcommand{\transform}[3]{(\row{#1}{#3};\ \row{#2}{#3})}
\newcommand{\twovec}[2]{\left[\begin{array}{c}#1\\#2\end{array}\right]}

\begin{document}

\title{Compositions of weighted games and almost homogeneity}
\author{Dmitriy Kvasov}
\address{School of Political Science and Economics, Waseda University, Tokyo, Japan.}
\email{dmitriy.kvasov@waseda.jp}

\author{Arkadii Slinko}
\address{Department of Mathematics, University of Auckland, Auckland, New Zealand.}
\email{a.slinko@auckland.ac.nz}



\begin{abstract}
Substituting a simple game $H$ for a single player $g$ of a simple game $G$ produces a composition $G\circ_g H$, a special case of Shapley's compound simple games. We prove that when $G$ is weighted, the composition $G\circ_g H$ is weighted for every weighted game $H$ if and only if $g$ is least desirable and $G$ has a representation in which all minimal winning coalitions containing $g$ have the same weight; we call such games almost homogeneous. Sufficiency, stated in terms of integer weights, is due to Mezei and was rediscovered by Freeman and Slinko, who asked whether it is also necessary.

We characterise homogeneous and almost homogeneous games by the absence of certain variants of certificates of nonweightedness. We show that a certificate witnessing that $G$ is not almost homogeneous can be turned into a certificate of nonweightedness, of the same length, for the composition of $G$ with a suitable $k$-out-of-$n$ game.
\end{abstract}

\maketitle

\section{Introduction}

Shapley~\cite{Shapley1962} introduced compound simple games as \enquote{ways of putting games together to make bigger games}, and further studied them in~\cite{Shapley1964}.  Martin~\cite{Martin1993} reinvented the special case in which a game is substituted for a single player, under the name \enquote{insertion}. Beimel, Tassa and Weinreb~\cite{BeimelTassaWeinreb2008}, Farr\`as and Padr\'o~\cite{FarrasPadro2012}, and Hameed and Slinko~\cite{HameedSlinko2015} used it to characterise ideal weighted threshold secret sharing access structures by reducing their description to the description of indecomposable ones. Yet even for weighted games the properties of compositions are not fully understood. The main result of this paper is a necessary and sufficient condition on a weighted game $G$ and a player $g$ of $G$ for the composition $G\circ_g H$ to be weighted for every weighted game $H$. The condition is that $g$ is least desirable and that $G$ has a weighted representation in which all minimal winning coalitions containing $g$ have the same weight; we call $G$ almost homogeneous if it has such a representation. The sufficiency of this condition, stated in terms of integer weights, goes back to Mezei (unpublished; see Elgot~\cite[\S\,IV]{Elgot1961} and Muroga~\cite[Theorem~8.1.1.3]{Muroga1971}) and was rediscovered by Freeman and Slinko~\cite{FreemanSlinko2013, FreemanSlinko2017}, who asked whether it is also necessary.\par\medskip

We first recall some standard definitions. A \emph{simple game} is a pair $G=(P,W)$, where $P$ is a finite set of players and $W$ is a family of subsets of $P$, called \emph{winning coalitions}, such that every superset of a winning coalition is winning. The other subsets of $P$ are called \emph{losing}. A winning coalition is \emph{minimal} if all its proper subsets are losing. A player is a \emph{dummy} if it belongs to no minimal winning coalition. Throughout, we consider games without dummies. For a coalition $S$ and a player $p$, we write $S\cup p$ and $S\setminus p$ for $S\cup\{p\}$ and $S\setminus\{p\}$.

A game $G$ is \emph{weighted} if every player $p$ can be given a weight $w(p)$ and there is a quota $q$ such that a coalition $S$ is winning if and only if $w(S)\ge q$, where $w(S)=\sum_{p\in S}w(p)$. Such a pair $[q;w]$ is a \emph{weighted representation} of $G$. It is an \emph{integer} representation if all weights and the quota are integers. In games without dummies, any weighted representation has all weights positive.

A player $p$ is \emph{at least as desirable} as a player $p'$ if, for every coalition $S$ containing neither of them, $S\cup p$ wins whenever $S\cup p'$ wins. Two players are \emph{equivalent} if each is at least as desirable as the other; equivalent players are interchangeable. A game is \emph{complete} if, for any two players, one is at least as desirable as the other. A player $g$ is \emph{least desirable} if every player is at least as desirable as $g$. Weighted games are complete: in any representation, a player is at least as desirable as every player of equal or smaller weight.

\begin{definition}
A sequence of coalitions of a game $G$
\[
\transform{X}{Y}{j}
\]
is a \emph{trading transform} of $G$ if $\#\{i\mid p\in X_i\}=\#\{i\mid p\in Y_i\}$ for every player $p$.
\end{definition}

In other words, the coalitions $\row Yj$ are formed by rearranging the players of the coalitions $\row Xj$. The number $j$ is the \emph{length} of the trading transform.\par\medskip

Elgot~\cite{Elgot1961} and, independently, Taylor and Zwicker~\cite{TaylorZwicker1992, TaylorZwicker1999} characterised weighted games in terms of trading transforms. Following Gvozdeva and Slinko~\cite{GvozdevaSlinko2011}, we call a trading transform of a game $G$ with all $X_i$ winning and all $Y_i$ losing a \emph{certificate of nonweightedness}.

\begin{theorem}\label{thm:certificate}
A game is weighted if and only if it has no certificate of nonweightedness.
\end{theorem}

We next turn to compositions of games. Suppose that a member of the board of a large company retires. It may be sensible to replace this member by a group of experts who follow a procedure. First, the experts vote among themselves to determine how to cast their collective vote. Then, their representative casts the retiring member's vote at the board meeting. Can the votes be reallocated so that the experts vote individually at the board meeting and the result of voting is always the same as if they had followed the two-step procedure? We will show that this is possible for every group of experts exactly when the board's voting rule has a special structure.\par\medskip

We now define the special case of Shapley's construction in which a game is substituted for a single player. Let $G=(P_G,W_G)$ and $H=(P_H,W_H)$ be games with disjoint sets of players, and let $g$ be a player of $G$.

\begin{definition}
The \emph{composition} $C=G\circ_g H$ is the game whose set of players is $P_C=(P_G\setminus g)\cup P_H$ and in which a coalition $S$ wins if and only if either $S\cap P_G$ wins in $G$, or $(S\cap P_G)\cup g$ wins in $G$ and $S\cap P_H$ wins in $H$.
\end{definition}

A winning coalition of $G$ that does not contain $g$ remains winning in $C$, and a winning coalition of $G$ that contains $g$ and loses without it is winning in $C$ exactly when $g$ is replaced by a winning coalition of $H$. In the story above, $G$ is the board, $g$ the retiring member and $H$ the group of experts, and the question is when $C$ is weighted for every weighted game $H$.\par\medskip

Hameed and Slinko~\cite[Lemma~5.1]{HameedSlinko2015} proved the following result.

\begin{lemma}\label{lem:composition-hs}
Let $G$ and $H$ be games, and suppose that $H$ has at least two minimal winning coalitions and that one of them has at least two players. If a player $g$ of $G$ is more desirable than some other player of $G$, then $G\circ_g H$ is not complete.
\end{lemma}

Since weighted games are complete, this means that, for a weighted game $G$, the composition $G\circ_g H$ is weighted for every weighted game $H$ only if $g$ is a least desirable player of $G$. An early example of this is due to Gurk and Isbell~\cite[p.~259]{GurkIsbell1959}: substituting $[2;1,1,1]$ for the player of weight~$2$ in $[3;2,1,1,1]$ produces a game that is not weighted. But even when $g$ is least desirable, the composition need not be weighted: substituting the game $H=[2;1,1]$, with players $h_1$ and $h_2$, for a player $g$ of weight~$2$ in the game $G=[6;3,3,2,2,2]$ produces a game that is not weighted. Let $a_1$ and $a_2$ be the players of weight~$3$ and $b_1$ and $b_2$ be the remaining players of weight~$2$. Then
\[
(\{a_1,a_2\},\{b_1,b_2,h_1,h_2\};\ \{a_1,b_1,h_1\},\{a_2,b_2,h_2\})
\]
is a certificate of nonweightedness for $G\circ_g H$. So a further condition on $G$ is needed.\par\medskip

Mezei (see~\cite[\S\,IV]{Elgot1961}) and Freeman and Slinko~\cite{FreemanSlinko2013} obtained the following sufficient condition.

\begin{theorem}\label{thm:composition-mezei}
If a game $G$ has an integer representation in which a player $g$ has weight one, then $G\circ_g H$ is weighted for every weighted game $H$.
\end{theorem}

In Section~2 we define homogeneous and almost homogeneous games and show that the condition of Theorem~\ref{thm:composition-mezei} holds exactly when $g$ is least desirable and $G$ is almost homogeneous. In Section~3 we show that this condition is also necessary.

\section{Homogeneity and almost homogeneity}

Weightedness requires every winning coalition to weigh more than every losing one, but the weights of minimal winning coalitions may vary. Since removing any player from a minimal winning coalition makes it losing, this variation is always less than the weight of the heaviest player. Some games have representations that remove this variation entirely.

\begin{definition}
A game is \emph{homogeneous} if it has a weighted representation in which all minimal winning coalitions have the same weight.
\end{definition}

Constant-sum homogeneous games were introduced by von~Neumann and Morgenstern~\cite[\S\,50.2]{vonNeumannMorgenstern1944} and in general form by Shapley~\cite{Shapley1962}, and have been studied extensively since~\cite{Isbell1956,Ostmann1987,Rosenmuller1987,Sudholter1989}.\par\medskip

For the minimal winning coalitions containing a least desirable player $g$, the variation is smaller: it is always less than the weight of $g$. Games that have representations that remove only this smaller variation are the subject of this paper.

\begin{definition}
A game is \emph{almost homogeneous} if it has a weighted representation in which all minimal winning coalitions containing a least desirable player $g$ have the same weight.
\end{definition}

Any two least desirable players are equivalent, and hence interchangeable, so whether a game is almost homogeneous does not depend on the choice of $g$. Every homogeneous game is almost homogeneous. The converse is not true: the game $[3;2,2,1,1]$ is not homogeneous, but the weights of all minimal winning coalitions containing a player of weight 1 are the same.\par\medskip

Theorem~\ref{thm:certificate} characterises weighted games by the absence of certificates. We characterise homogeneous and almost homogeneous games in the same way: the defining property is a linear condition on the weights, and the obstruction to it is a trading transform. Our main tool is a variant of Farkas' lemma (see, e.g., \cite[Corollary~7.1e]{Schrijver1986}).

\begin{lemma}
A system $Ax\ge b$ of linear inequalities has no solution if and only if there is a vector $y\ge 0$ such that $y^{T}A=0$ and $y^{T}b>0$. If $A$ and $b$ are rational, then $y$ can be chosen integral.
\end{lemma}

Throughout, $g$ is a least desirable player of a game $G$. A coalition $S$ not containing $g$ is \emph{pre-swing} if $S$ loses but $S\cup g$ wins. Every coalition not containing $g$ is exactly one of the following: winning, pre-swing, or losing even with $g$.\par\medskip

Suppose $G$ has a weighted representation in which all minimal winning coalitions containing $g$ have the same weight $m$. Then pre-swing coalitions weigh exactly $m-w(g)$: $S\cup g$ is minimal winning for every pre-swing $S$ because $g$ is least desirable. Winning coalitions weigh more, and coalitions losing even with $g$ weigh less.

\begin{definition}
A trading transform
$
\transform{X}{Y}{j}
$
of a game $G$ is a \emph{$g$-certificate} if its coalitions do not contain $g$, every $X_i$ is winning or pre-swing, every $Y_i$ is pre-swing or losing even with $g$, and not all of its coalitions are pre-swing.
\end{definition}

\begin{proposition}\label{prop:g-certificate}
A game with a least desirable player $g$ is almost homogeneous if and only if it has no $g$-certificate.
\end{proposition}

\begin{proof}
Suppose that a game $G$ is almost homogeneous,  and take a weighted representation in which all minimal winning coalitions containing $g$ have the same weight $m$. In a $g$-certificate $\transform{X}{Y}{j}$ every $X_i$ weighs at least $m-w(g)$, every $Y_i$ weighs at most $m-w(g)$, and at least one of these inequalities is strict, so $\sum_i w(X_i)>\sum_i w(Y_i)$. But a trading transform preserves total weight, since every player occurs as often among the $X_i$ as among the $Y_i$. So $G$ has no $g$-certificate.

Conversely, suppose that $G$ has no $g$-certificate. We then find weights for which $G$ is almost homogeneous. Consider the linear system in weights $w=(\row wn)^T$, where $n$ is the number of players, and a level $t$, with one constraint for each coalition $S$ that does not contain $g$:
\begin{equation}\label{eq:level}
\begin{aligned}
w(S)-t&\ge 1 &&\text{if $S$ is winning},\\
w(S)-t&=0 &&\text{if $S$ is pre-swing},\\
t-w(S)&\ge 1 &&\text{if $S$ is losing even with $g$}.
\end{aligned}
\end{equation}

Suppose that system~\eqref{eq:level} has no solution. We replace each equation $w(S)-t=0$ with the two inequalities $w(S)-t\ge 0$ and $t-w(S)\ge 0$. The resulting system
\[
A\twovec{w}{t}\ge\mathbf b
\]
is equivalent to the original one and has rational data. The rows of $A$ correspond to the inequalities: one row for each winning coalition and for each coalition losing even with $g$, and two rows for each pre-swing coalition. The columns of $A$ correspond to the weights $\row wn$ and the level $t$. 

By Farkas' lemma there is a vector $y$ with $y^TA=0$ and $y^T\mathbf b>0$ whose coefficients corresponding to a coalition $S$ are nonnegative integers: $\lambda_S$ for $S$ winning, $\nu_S$ for $S$ losing even with $g$, and $\mu^+_S$, $\mu^-_S$ ($\mu^+_S$ for $w(S)-t\ge0$ and $\mu^-_S$ for $t-w(S)\ge0$) for pre-swing $S$.

Let $\row{\mathbf a}{n+1}$ be the columns of $A$, the first $n$ for the weights of the players and the last for $t$, and let $A'=[\row{\mathbf a}{n}]$. Writing $\chi_S$ for the characteristic vector of $S$, we have
\begin{equation}\label{eq:ncolumns}
y^TA'=\sum\lambda_S\chi_S+\sum\mu^+_S\chi_S-\sum\nu_S\chi_S-\sum\mu^-_S\chi_S=0,
\end{equation}
\begin{equation}\label{eq:n+1column}
y^T\mathbf a_{n+1}=\sum\nu_S+\sum\mu^-_S-\sum\lambda_S-\sum\mu^+_S=0,
\end{equation}
and
\begin{equation}\label{eq:bcolumn}
y^T\mathbf b=\sum\lambda_S+\sum\nu_S>0.
\end{equation}
Let $\row Xj$ consist of each winning $S$ taken $\lambda_S$ times and each pre-swing $S$ taken $\mu^+_S$ times, and let $\row Y{j'}$ consist of each $S$ losing even with $g$ taken $\nu_S$ times and each pre-swing $S$ taken $\mu^-_S$ times. By~\eqref{eq:n+1column} $j=j'$, by~\eqref{eq:ncolumns} every player occurs as often among the $X_i$ as among the $Y_i$, and by~\eqref{eq:bcolumn} not all of these coalitions are pre-swing. So $\transform{X}{Y}{j}$ is a $g$-certificate, a contradiction.

So system~\eqref{eq:level} has a solution $(w,t)$. Since $w(g)$ does not occur in the system (the corresponding column of $A$ consists entirely of zeros), we are free to choose any value for it. We take $w(g)=1$, the margin in~\eqref{eq:level}, and let $q=t+1$. We show that $[q;w]$ is a weighted representation of $G$ in which every minimal winning coalition containing $g$ weighs exactly $q$. Every coalition of $G$ is either a coalition $S$ not containing $g$ or such a coalition together with $g$, so it suffices to check $S$ and $S\cup g$ for each of the three kinds of $S$. If $S$ is winning, then so is $S\cup g$, and both weigh at least $t+1=q$. If $S$ is pre-swing, then $S$ loses and weighs $t<q$, while $S\cup g$ wins and weighs exactly $t+1=q$. If $S$ is losing even with $g$, then both lose; since $w(S)\le t-1$, both weigh at most $t<q$. Thus a coalition wins exactly when its weight is at least $q$. Finally, a minimal winning coalition containing $g$ is $S\cup g$ with $S$ pre-swing, so it weighs exactly $q$. Hence $G$ is almost homogeneous.
\end{proof}

\begin{corollary}\label{cor:weight-one}
A game is almost homogeneous if and only if it has an integer representation in which the minimum weight is one.
\end{corollary}

\begin{proof}
Suppose a game $G$ is almost homogeneous. Take a weighted representation in which all minimal winning coalitions containing $g$ weigh $m$. Then the weights of the players other than $g$ and the level $t=m-w(g)$ satisfy:
\[
\begin{aligned}
w(S)&>t &&\text{if $S$ is winning},\\
w(S)&=t &&\text{if $S$ is pre-swing},\\
w(S)&<t &&\text{if $S$ is losing even with $g$}.
\end{aligned}
\]
These constraints have integer coefficients and no constant terms. The equations define a linear subspace in which rational points are dense, and the strict inequalities define a nonempty open subset of it, which therefore contains a rational point. Scaling this point gives an integer solution. For integers a strict inequality holds with a margin of at least one, so this solution satisfies~\eqref{eq:level}. The construction in the proof of Proposition~\ref{prop:g-certificate} then gives an integer representation of $G$ with $w(g)=1$. All its weights are positive integers, so the minimum weight is one.

Conversely, let $[q;w]$ be an integer representation of a game $G$ in which the minimum weight is one. A player of weight one is least desirable, since every player weighs at least as much. As almost homogeneity does not depend on the choice of a least desirable player, we may take any player of weight one as $g$. Then a pre-swing coalition $S$ weighs at most $q-1$ because it loses and has integer weight, and at least $q-1$ because $S\cup g$ wins, so $S\cup g$ weighs exactly $q$. Every minimal winning coalition containing $g$ is of this form, so $G$ is almost homogeneous.
\end{proof}

In an integer representation the weights of pre-swing coalitions lie among the $w(g)$ integer values $q-w(g),\dots,q-1$. Assigning weight one to the player~$g$ collapses this range to a single value.

By Corollary~\ref{cor:weight-one}, the condition of Theorem~\ref{thm:composition-mezei} holds exactly when $g$ is least desirable and $G$ is almost homogeneous. Freeman and Slinko~\cite{FreemanSlinko2013} originally defined almost homogeneous games as games with an integer representation in which the minimum weight is one.\par\medskip

Homogeneous games can be characterised in a similar way. If in some weighted representation all minimal winning coalitions have the same weight, then this common weight can serve as the new quota: every winning coalition contains a minimal one, so it weighs at least the new quota, and every losing coalition weighs less than the old quota, which is at most the new quota. Then minimal winning coalitions weigh exactly the quota, other winning coalitions weigh more, and losing coalitions weigh less.

\begin{definition}
A trading transform
$
\transform{X}{Y}{j}
$
of a game $G$ is a \emph{certificate of nonhomogeneity} if every $X_i$ is winning, every $Y_i$ is losing or minimal winning, and not all of its coalitions are minimal winning.
\end{definition}

\begin{proposition}\label{prop:h-certificate}
A game is homogeneous if and only if it has no certificate of nonhomogeneity.
\end{proposition}

\begin{proof}
An argument similar to the proof of Proposition~\ref{prop:g-certificate} applies to the following system in weights $w$ and a quota $q$, with one constraint for each coalition $S$:
\[
\begin{aligned}
w(S)-q&\ge 1 &&\text{if $S$ is winning but not minimal winning},\\
w(S)-q&=0 &&\text{if $S$ is minimal winning},\\
q-w(S)&\ge 1 &&\text{if $S$ is losing}.
\end{aligned}
\]
A weighted representation in which all minimal winning coalitions weigh exactly the quota satisfies the system after rescaling, and a certificate of nonhomogeneity contradicts it by the same count. If the system has no solution, Farkas' lemma gives a certificate of nonhomogeneity exactly as before; minimal winning coalitions now play the role of pre-swing coalitions. If there is a solution, then it is already such a representation, so no additional construction is needed.
\end{proof}

For almost homogeneous games Corollary~\ref{cor:weight-one} was straightforward: the weight of $g$ does not enter system~\eqref{eq:level}, so it could simply be chosen to be one. For homogeneous games every weight enters the corresponding system, and the analogous statement is a deeper fact: every homogeneous game has an integer representation in which all minimal winning coalitions have the same weight and the minimum weight is one. This was proved by Ostmann~\cite{Ostmann1987} for proper games and by Rosenm\"uller~\cite[Theorem~4.2]{Rosenmuller1987} in general. For constant-sum games, Isbell~\cite{Isbell1956} had shown that these weights are the minimum integer weights: no integer representation gives any player a smaller weight.\par\medskip

The three kinds of certificates are closely related, reflecting the fact that every homogeneous game is almost homogeneous and every almost homogeneous game is weighted. A certificate of nonweightedness is a certificate of nonhomogeneity, and $g$-certificates lie between the two: deleting $g$ from every coalition of a certificate of nonweightedness produces a $g$-certificate and adding $g$ to every coalition of a $g$-certificate produces a certificate of nonhomogeneity.

Indeed, let $\transform{X}{Y}{j}$ be a certificate of nonweightedness. Since $g$ occurs as often among the $X_i$ as among the $Y_i$, deleting it gives a trading transform. Each $X_i$ wins, so $X_i\setminus g$ is winning or pre-swing; each $Y_i$ loses, so $Y_i\setminus g$ is pre-swing or losing even with $g$. If some $X_i$ does not contain $g$, then $X_i\setminus g=X_i$ is winning; otherwise every $X_i$ contains $g$, hence so does every $Y_i$, and each $Y_i\setminus g$ loses even with $g$. In either case not all coalitions are pre-swing.

Now let $\transform{X}{Y}{j}$ be a $g$-certificate. Adding $g$ to every coalition gives a trading transform in which each $X_i \cup g$ wins. Each $Y_i \cup g$ is minimal winning if $Y_i$ is pre-swing, because $g$ is least desirable, and losing if $Y_i$ loses even with $g$. A coalition that is not pre-swing becomes either $X_i\cup g$ with $X_i$ winning, which is winning but not minimal winning, or $Y_i\cup g$ with $Y_i$ losing even with $g$, which is losing. So not all coalitions are minimal winning, and the result is a certificate of nonhomogeneity.

\section{Compositions}

We now answer the question of Freeman and Slinko: Is almost homogeneity of $G$ necessary for the composition $G\circ_g H$ to be weighted for every weighted game $H$ when $g$ is a least desirable player of $G$? We prove that it is. Moreover, if $G$ is not almost homogeneous, the game $H$ witnessing nonweightedness of the composition can always be chosen to be a $k$-out-of-$n$ game.\par\medskip

For $1\le k\le n$, let $M_{n,k}=[k;1,\dots,1]$ denote the $k$-out-of-$n$ game, that is, the game in which a coalition is winning if and only if it has at least $k$ players.\par\medskip

Let $\transform{X}{Y}{j}$ be a $g$-certificate. In the composition $G\circ_g M_{n,k}$ the player $g$ is replaced by the $n$ players of $M_{n,k}$, so the natural next step is to add some of them to each $X_i$ and each $Y_i$; this does not change the length $j$. We want every $X_i$ to win, every $Y_i$ to lose, and each new player to occur as often among the $X_i$ as among the $Y_i$. In $M_{n,k}$ only the number of new players in a coalition matters, so the question is whether these numbers can be balanced. This is where the bounds on $k$ and $n$ come from.

For length two and a certificate in which some $X_i$ is winning, a construction of this kind was given by Hameed and Slinko~\cite[Lemma~7.4]{HameedSlinko2015}.

\begin{proposition}\label{prop:lifting}
If a game $G$ has a $g$-certificate of length $j$, then $G\circ_g M_{n,k}$ has a certificate of nonweightedness of length $j$ for all $k\ge j$ and $n\ge k+j-1$.
\end{proposition}

\begin{proof}
Let $\transform{X}{Y}{j}$ be a $g$-certificate, let $a$ be the number of winning $X_i$, and let $b$ be the number of $Y_i$ losing even with $g$. Since not all coalitions of a $g$-certificate are pre-swing, $a+b\ge1$; the other $j-a$ of the $X_i$ and the other $j-b$ of the $Y_i$ are pre-swing. We add $c_i$ players of $M_{n,k}$ to $X_i$ and $d_i$ players of $M_{n,k}$ to $Y_i$, where the $c_i$ and $d_i$ are integers between $0$ and $n$, and determine which values work.

A winning $X_i$ still wins in $G\circ_g M_{n,k}$ whatever we add to it. A pre-swing $X_i$ wins in $G\circ_g M_{n,k}$ once $c_i\ge k$, because then the added players win in $M_{n,k}$ and $X_i\cup g$ wins in $G$. Likewise, a $Y_i$ losing even with $g$ still loses whatever we add to it, and a pre-swing $Y_i$ still loses as long as $d_i\le k-1$, because then the added players lose in $M_{n,k}$ and $Y_i$ loses in $G$.

So the sum of the $c_i$ can be any integer from $k(j-a)$ to $nj$, and the sum of the $d_i$ any integer from $0$ to $(k-1)(j-b)+nb$. These ranges meet if $k(j-a)\le (k-1)(j-b)+nb$, that is, if $ka+(n-k+1)b\ge j$. Since $a + b \geq 1$, at least one of $a$ and $b$ is positive. Both terms on the left are nonnegative; if $a\ge 1$, then $ka\ge k\ge j$, and if $b\ge 1$, then $(n-k+1)b\ge n-k+1\ge j$.

Choose the $c_i$ and $d_i$ so that the two sums have a common value $r$, number the players of $M_{n,k}$ from $1$ to $n$, and write down the first $r$ terms of the sequence $1,2,\dots,n,1,2,\dots$. Cut these terms into consecutive blocks of lengths $\row cj$ and add the $i$th block to $X_i$; cut them again into consecutive blocks of lengths $\row dj$ and add the $i$th block to $Y_i$. A block has at most $n$ consecutive terms, so its players are distinct, and every player of $M_{n,k}$ is added to the $X_i$ exactly as often as to the $Y_i$, namely as often as it occurs among the $r$ terms.

The $X_i$ and the $Y_i$ were balanced to begin with, so the enlarged coalitions form a trading transform of $G\circ_g M_{n,k}$ of length $j$. Every enlarged $X_i$ wins and every enlarged $Y_i$ loses, so this trading transform is a certificate of nonweightedness.
\end{proof}

Conversely, a certificate of nonweightedness for a composition can always be restricted to a certificate for one of its parts.

\begin{lemma}\label{lem:restriction}
Let $H$ be a game. If $G\circ_g H$ has a certificate of nonweightedness of length $j$, then either $G$ has a $g$-certificate of length $j$ or $H$ has a certificate of nonweightedness of length $j$.
\end{lemma}

\begin{proof}
Let $\transform{X}{Y}{j}$ be a certificate of nonweightedness for $G\circ_g H$, and split each of its coalitions $Z$ as $Z=Z'\cup Z''$, where $Z'$ consists of players of $G$ and $Z''$ of players of $H$. Every player occurs as often among the $X_i$ as among the $Y_i$, so $\transform{X'}{Y'}{j}$ is a trading transform of $G$ whose coalitions do not contain $g$, and $\transform{X''}{Y''}{j}$ is a trading transform of $H$. Recall that a coalition $Z$ wins in $G\circ_g H$ exactly when $Z'$ wins in $G$, or $Z'\cup g$ wins in $G$ and $Z''$ wins in $H$. Since $X_i$ wins, $X'_i$ is winning or pre-swing; since $Y_i$ loses, $Y'_i$ loses, so it is pre-swing or losing even with $g$. If not all of the $X'_i$ and $Y'_i$ are pre-swing, the first trading transform is a $g$-certificate. Otherwise every $X'_i$ is pre-swing, so $X''_i$ wins in $H$, and every $Y'_i$ is pre-swing, so $Y''_i$ loses in $H$; then the second trading transform is a certificate of nonweightedness for $H$.
\end{proof}

We illustrate Proposition~\ref{prop:lifting} and Lemma~\ref{lem:restriction} with a game from Freeman and Slinko~\cite{FreemanSlinko2013}. Let $G=[7;3,3,2,2,2,2]$, with players $a_1$, $a_2$ of weight~$3$ and $b_1$, $b_2$, $b_3$, $g$ of weight~$2$, and let the players of $M_{3,2}$ be $1,2,3$. The composition $G\circ_g M_{3,2}$ is not weighted: a certificate of nonweightedness is
\[
(\{a_1,b_1,b_2\},\{a_2,b_3,1,2\};\ \{a_1,a_2,1\},\{b_1,b_2,b_3,2\}).
\]
Removing the players of $M_{3,2}$, as in the proof of Lemma~\ref{lem:restriction}, gives the $g$-certificate
\[
(\{a_1,b_1,b_2\},\{a_2,b_3\};\ \{a_1,a_2\},\{b_1,b_2,b_3\})
\]
of $G$, in which $\{a_1,b_1,b_2\}$ wins and the other three coalitions are pre-swing; so $G$ is not almost homogeneous. Conversely, the construction in the proof of Proposition~\ref{prop:lifting} with $k=2$ and $n=3$ lifts this $g$-certificate back. Here $a=1$ and $b=0$, so both sums must equal $2$: the block $\{1,2\}$ goes to $\{a_2,b_3\}$, and the blocks $\{1\}$ and $\{2\}$ go to $\{a_1,a_2\}$ and $\{b_1,b_2,b_3\}$. The result is exactly the certificate we started with.

\begin{theorem}\label{thm:composition}
Let $G$ be a weighted game and $g$ a player of $G$. The composition $G\circ_g H$ is weighted for every weighted game $H$ if and only if $g$ is a least desirable player of $G$ and $G$ is almost homogeneous.
\end{theorem}

\begin{proof}
Suppose that $g$ is not a least desirable player of $G$. Since $G$ is complete, $g$ is more desirable than some other player of $G$. For $1<k<n$ the game $M_{n,k}$ has at least two minimal winning coalitions, each with at least two players. So by Lemma~\ref{lem:composition-hs} the composition $G\circ_g M_{n,k}$ is not complete, and hence not weighted.

Now let $g$ be a least desirable player of $G$. Suppose that $G$ is almost homogeneous and $H$ is weighted. By Proposition~\ref{prop:g-certificate}, $G$ has no $g$-certificate, and by Theorem~\ref{thm:certificate}, $H$ has no certificate of nonweightedness. By Lemma~\ref{lem:restriction}, $G\circ_g H$ then has no certificate of nonweightedness, so it is weighted. Conversely, if $G$ is not almost homogeneous, then it has a $g$-certificate by Proposition~\ref{prop:g-certificate}, and by Proposition~\ref{prop:lifting} the composition $G\circ_g M_{n,k}$ is not weighted for suitable $k$ and $n$.
\end{proof}

The sufficiency part of this proof, together with Corollary~\ref{cor:weight-one}, gives a proof of Theorem~\ref{thm:composition-mezei} by certificates, without constructing weights.\par\medskip

For every $k$-out-of-$n$ game $M_{n,k}$, every weighted game $H$ and every player $h$ of $M_{n,k}$, the composition $M_{n,k}\circ_h H$ is  weighted. Indeed, the representation $[k;1,\dots,1]$ has integer weights with minimum weight one, so $M_{n,k}$ is almost homogeneous by Corollary~\ref{cor:weight-one}, and every player of $M_{n,k}$ is least desirable; Theorem~\ref{thm:composition} applies. This was shown by Hameed and Slinko~\cite[Theorem~4.4]{HameedSlinko2015}, and it also follows directly from Theorem~\ref{thm:composition-mezei}.

\begin{corollary}\label{cor:length}
Suppose that $G$ is not almost homogeneous, and let $j$ be the length of a shortest $g$-certificate of $G$. Then every certificate of nonweightedness for a composition $G\circ_g H$ with $H$ weighted has length at least $j$, and for $k\ge j$ and $n\ge k+j-1$ the composition $G\circ_g M_{n,k}$ has one of length exactly $j$.
\end{corollary}

\begin{proof}
If a composition $G\circ_g H$ with $H$ weighted has a certificate of nonweightedness of length $\ell$, then, by Lemma~\ref{lem:restriction}, $G$ has a $g$-certificate of length $\ell$, since $H$ has no certificate of nonweightedness; hence $\ell\ge j$. The second claim is Proposition~\ref{prop:lifting} applied to a shortest $g$-certificate.
\end{proof}

Every $g$-certificate has length at least~$2$, but shortest $g$-certificates can be longer. Let $G=[68;20,17,16,16,13,11,11,9,7,2]$, let $g$ be the player of weight~$2$, and number the other players $1,\dots,9$ in the order of their weights, starting from the heaviest. Then
\[
(\{1,3,4,8,9\},\{3,4,5,6,7\},\{1,2,6,7,9\};\ \{2,3,4,6,9\},\{1,4,6,7,8\},\{1,3,5,7,9\})
\]
is a $g$-certificate of length~$3$: the first coalition weighs $68$ and wins, and the other five weigh $67$, $66$, $67$, $67$ and $67$ and are pre-swing. A computer search shows that $G$ has no $g$-certificate of length~$2$, so the shortest $g$-certificates of $G$ have length $j=3$. Corollary~\ref{cor:length} with $k=3$ and $n=5$ then shows that every certificate of nonweightedness for $G\circ_g M_{5,3}$ has length at least~$3$, and that one of length exactly~$3$ exists.\par\medskip

Shortest certificates of nonweightedness can be arbitrarily long. We do not know whether the same holds for $g$-certificates. Is there a constant $J$ such that every weighted game that is not almost homogeneous has a $g$-certificate of length at most $J$? If so, then, by Proposition~\ref{prop:lifting}, there is a single $k$-out-of-$n$ game whose substitution for $g$ makes every weighted game that is not almost homogeneous nonweighted.

\bibliographystyle{amsplain}
\bibliography{AH}

\providecommand{\bysame}{\leavevmode\hbox to3em{\hrulefill}\thinspace}
\providecommand{\MR}{\relax\ifhmode\unskip\space\fi MR }
\providecommand{\MRhref}[2]{%
  \href{http://www.ams.org/mathscinet-getitem?mr=#1}{#2}
}
\providecommand{\href}[2]{#2}
\begin{thebibliography}{10}

\bibitem{BeimelTassaWeinreb2008}
Amos Beimel, Tamir Tassa, and Enav Weinreb, \emph{Characterizing ideal weighted
  threshold secret sharing}, SIAM Journal on Discrete Mathematics \textbf{22}
  (2008), no.~1, 360--397.

\bibitem{Elgot1961}
Calvin~C. Elgot, \emph{Truth functions realizable by single threshold organs},
  Switching Circuit Theory and Logical Design, American Institute of Electrical
  Engineers, 1961, pp.~225--245.

\bibitem{FarrasPadro2012}
Oriol Farr{\`a}s and Carles Padr{\'o}, \emph{Ideal hierarchical secret sharing
  schemes}, IEEE Transactions on Information Theory \textbf{58} (2012), no.~5,
  3273--3286.

\bibitem{FreemanSlinko2013}
Rupert Freeman and Arkadii Slinko, \emph{On compositions of weighted simple
  games}, Unpublished manuscript, 2013.

\bibitem{FreemanSlinko2017}
\bysame, \emph{On compositions of weighted simple games}, Sovremennaya
  Matematika i Kontseptsii Innovatsionnogo Matematicheskogo Obrazovaniya
  \textbf{4} (2017), no.~1, 51--60.

\bibitem{GurkIsbell1959}
Herbert~M. Gurk and John~R. Isbell, \emph{Simple solutions}, Contributions to
  the Theory of Games {IV} (Albert~W. Tucker and R.~Duncan Luce, eds.),
  Princeton University Press, Princeton, 1959, pp.~247--265.

\bibitem{GvozdevaSlinko2011}
Tatiana Gvozdeva and Arkadii Slinko, \emph{Weighted and roughly weighted simple
  games}, Mathematical Social Sciences \textbf{61} (2011), 20--30.

\bibitem{HameedSlinko2015}
Ali Hameed and Arkadii Slinko, \emph{A characterisation of ideal weighted
  secret sharing schemes}, Journal of Mathematical Cryptology \textbf{9}
  (2015), no.~4, 227--244.

\bibitem{Isbell1956}
John~R. Isbell, \emph{A class of majority games}, The Quarterly Journal of
  Mathematics, Oxford (2) \textbf{7} (1956), 183--187.

\bibitem{Martin1993}
Keith~M. Martin, \emph{New secret sharing schemes from old}, Journal of
  Combinatorial Mathematics and Combinatorial Computing \textbf{14} (1993),
  65--77.

\bibitem{Muroga1971}
Saburo Muroga, \emph{Threshold logic and its applications}, Wiley-Interscience,
  New York, 1971.

\bibitem{Ostmann1987}
Axel Ostmann, \emph{On the minimal representation of homogeneous games},
  International Journal of Game Theory \textbf{16} (1987), 69--81.

\bibitem{Rosenmuller1987}
Joachim Rosenm{\"u}ller, \emph{Homogeneous games: recursive structure and
  computation}, Mathematics of Operations Research \textbf{12} (1987), no.~2,
  309--330.

\bibitem{Schrijver1986}
Alexander Schrijver, \emph{Theory of linear and integer programming}, John
  Wiley \& Sons, Chichester, 1986.

\bibitem{Shapley1962}
Lloyd~S. Shapley, \emph{Simple games: an outline of the descriptive theory},
  Behavioral Science \textbf{7} (1962), no.~1, 59--66.

\bibitem{Shapley1964}
\bysame, \emph{Solutions of compound simple games}, Advances in Game Theory
  (Melvin Dresher, Lloyd~S. Shapley, and Albert~W. Tucker, eds.), Princeton
  University Press, Princeton, 1964, pp.~267--305.

\bibitem{Sudholter1989}
Peter Sudh{\"o}lter, \emph{Homogeneous games as anti step functions},
  International Journal of Game Theory \textbf{18} (1989), 433--469.

\bibitem{TaylorZwicker1992}
Alan~D. Taylor and William~S. Zwicker, \emph{A characterization of weighted
  voting}, Proceedings of the American Mathematical Society \textbf{115}
  (1992), no.~4, 1089--1094.

\bibitem{TaylorZwicker1999}
\bysame, \emph{Simple games: Desirability relations, trading,
  pseudoweightings}, Princeton University Press, Princeton, 1999.

\bibitem{vonNeumannMorgenstern1944}
John von Neumann and Oskar Morgenstern, \emph{Theory of games and economic
  behavior}, Princeton University Press, Princeton, 1944.

\end{thebibliography}

\end{document}